# ON THE CANONICAL TOPOLOGICAL BASIS

G. Lusztig

## Introduction

**0.1.** We fix a simply laced Cartan datum $(I,\cdot)$ of finite type. (Thus, $I$ is a finite set and $i\cdot j\in\mathbf{Z}$ is defined for $i,j$ in $I$ and $i\cdot i=2$ for $i\in I$, $i\cdot j=j\cdot i\in\{0,-1\}$ for $i\neq j$; moreover, the symmetric matrix $(i\cdot j)$ indexed by $I\times I$ is positive definite.)

Let $\mathbf{U}$ be the Drinfeld-Jimbo quantum group over $\mathbf{Q}(v)$ ($v$ is an indeterminate) associated to $(I,\cdot)$ as in [L90, 1.2]. It has algebra generators $E_i,F_i,K_i,K_{-i}$ $(i\in I)$ with relations described in [L90, 1.2]. Let $\omega:\mathbf{U}\to\mathbf{U}$ be the algebra automorphism such that $E_i\mapsto F_i,F_i\mapsto E_i,K_i\mapsto K_{-i},K_{-i}\mapsto K_i$ for all $i\in I$. For any $\lambda\in\mathbf{N}[I]$ let $\underline{\Lambda}_\lambda$ be the simple $\mathbf{U}$-module defined in [L93, 3.5.6] (see also 3.1) and let ${}^\omega\underline{\Lambda}_\lambda$ be the $\mathbf{U}$-module with the same underlying vector spaces as $\underline{\Lambda}_\lambda$, in which the action of $u\in\mathbf{U}$ is the same as the action of $\omega(u)$ on $\underline{\Lambda}_\lambda$. In [L90] a $\mathbf{Q}(v)$-basis of $\underline{\Lambda}_\lambda$ (said to be the canonical basis, now denoted by $\mathbf{B}[\lambda]$) was defined and in [93, 24.3] the canonical basis of ${}^\omega\underline{\Lambda}_\lambda\otimes\underline{\Lambda}_{\lambda'}$ (now denoted by $\mathbf{B}[\lambda,\lambda']$) was defined (for $\lambda,\lambda'$ in $\mathbf{N}[I]$).

Let $\mathfrak{f}$ be the algebra over $\mathbf{Q}(v)$ with generators $\{\theta_i;i\in I\}$ defined in [L93, 1.2.5] in terms of $(I,\cdot)$. The map $\theta_i\mapsto E_i$ (resp. $\theta_i\mapsto F_i$) for $i\in I$ extends to an isomorphism $x\mapsto x^+$ (resp. $x\mapsto x^-$) of the algebra $\mathfrak{f}$ onto a subalgebra $\mathbf{U}^+$ (resp. $\mathbf{U}^-$) of $\mathbf{U}$.

In [L90] it is shown that there is a single basis of $\mathfrak{f}$ which gives rise to each of the bases $\mathbf{B}[\lambda]$ (for various $\lambda\in\mathbf{N}[I]$). Similarly the canonical bases $\mathbf{B}[\lambda,\lambda']$ (for various $\lambda,\lambda'$ in $\mathbf{N}[I]$) can be deduced from a single “canonical topological basis” $\hat{\mathbf{B}}$ of a completion of $\mathfrak{f}\otimes\mathfrak{f}$. (See 3.4.) This property was stated in [L93, 30.1.6] but the proof there was only sketched. In this paper we will give a proof of that property. One consequence is that (as a consequence of a positivity property of $\mathbf{B}[\lambda,\lambda']$ proved in [FH26]) the coefficients of $\hat{\mathbf{B}}$ are contained in $\mathbf{N}[v^{-1}]$ (see 3.5(a)), confirming a weak form of a conjecture in [L93, 30.2.2].

**0.2. Notation.** For $\nu=\sum_i\nu_i i\in\mathbf{N}[I]$ let $\mathfrak{f}_\nu$ be the subspace of $\mathfrak{f}$ spanned by the products $\theta_{i_1}\theta_{i_2}\dots\theta_{i_k}$ such that for any $i\in I$ the number of occurences of $i$ in $i_1,i_2,\dots,i_k$ is equal to $\nu_i$. We have $\mathfrak{f}=\oplus_{\nu\in\mathbf{N}[I]}\mathfrak{f}_\nu$. Let $\mathcal{A}=\mathbf{Z}[v,v^{-1}]\subset\mathbf{Q}(v)$. Let ${}_{\mathcal{A}}\mathfrak{f}$ be the $\mathcal{A}$-subalgebra of $\mathfrak{f}$ generated by the elements $\theta_i^{(c)}=\theta_i^c/\boxed{c}!$ for various $i \in I, c \in \mathbf{N}$. (We set $\boxed{c}! = \prod_{s=1}^{c} (v^s - v^{-s})/(v - v^{-1})$.) We have ${}_{\mathcal{A}}\mathfrak{f} = \oplus_{\nu \in \mathbf{N}[I]} {}_{\mathcal{A}}\mathfrak{f}_\nu$ where ${}_{\mathcal{A}}\mathfrak{f}_\nu = {}_{\mathcal{A}}\mathfrak{f} \cap \mathfrak{f}_\nu$.

Let $\bar{\ } : \mathbf{Q}(v) \to \mathbf{Q}(v)$ be the ring involution which sends $v^n$ to $v^{-n}$ for any $n \in \mathbf{N}$. Let $\bar{\ } : \mathfrak{f} \to \mathfrak{f}$ be the ring involution such that $\overline{g\theta_i} = \bar{g}\theta_i$ for any $i \in I, g \in \mathbf{Q}(v)$. This restricts for any $\nu$ to an involution $\mathfrak{f}_\nu \to \mathfrak{f}_\nu$.

Let $(,) : \mathfrak{f} \otimes \mathfrak{f} \to \mathbf{Q}(v)$ be the symmetric bilinear form defined in [L93, 1.2.3, 1.2.5]. This form is nondegenerate on each summand $\mathfrak{f}_\nu$. If $\beta_\nu$ is a basis of $\mathfrak{f}_\nu$ then for any $b \in \beta_\nu$ we can define $b^* \in \mathfrak{f}_\nu$ by $(b', b^*) = \delta_{b,b'}$ for any $b' \in \beta_\nu$. Then

$$\Theta_\nu =: (-v)^{\mathrm{tr}\nu} \sum_{b \in \beta_\nu} b \otimes b^* \in \mathfrak{f}_\nu \otimes \mathfrak{f}_\nu$$

(where $\mathrm{tr}\nu = \sum_i \nu_i$ for $\nu = \sum_i \nu_i i$) is independent of the choice of $\beta_\nu$.

Let $(\mathfrak{f} \otimes \mathfrak{f})\hat{\ } = \prod_{\nu,\nu' \text{ in } \mathbf{N}[I]} \mathfrak{f}_\nu \otimes \mathfrak{f}_{\nu'}$. This is a $\mathbf{Q}(v)$-algebra in an obvious way. Let $\bar{\ } : (\mathfrak{f} \otimes \mathfrak{f})\hat{\ } \to (\mathfrak{f} \otimes \mathfrak{f})\hat{\ }$ be the ring involution whose restriction to $\mathfrak{f}_\nu \otimes \mathfrak{f}_{\nu'}$ is $\bar{\ } \otimes \bar{\ }$.

We set

$$\Theta = \sum_{\nu \in \mathbf{N}[I]} \Theta_\nu \in (\mathfrak{f} \otimes \mathfrak{f})\hat{\ }.$$

This is a variant of Drinfeld's $R$-matrix, called the quasi-$R$-matrix, see [L93, 4.1.2].

We state the following result.

**Theorem 0.3.** *(a) For any $\nu \in \mathbf{N}[I]$, $\Theta_\nu$ is contained in the image of the obvious (injective) map ${}_{\mathcal{A}}\mathfrak{f}_\nu \otimes_{\mathcal{A}} {}_{\mathcal{A}}\mathfrak{f}_\nu \to \mathfrak{f}_\nu \otimes \mathfrak{f}_\nu$.*

*(b) We have $\Theta\bar{\Theta} = 1$.*

For the proof see [L93, 24.1.6], [L93, 4.1.3]. In §1 we give an alternative proof of (a) which gives a more explicit result than that of [L93, 24.1.6].

## 1. An alternative proof of 0.3(a)

**1.1.** For $i \in I, c \in \mathbf{N}$ we set $E_i^{(c)} := E_i^c / \boxed{c}! \in \mathbf{U}^+$.

Let $W$ be the Weyl group associated to $(I, \cdot)$ and let $s_i \in W$ be the simple reflection correspondig to $i \in I$. Let $w_0$ be the longest element of $W$. Let $\mathbf{h} = (i_1, i_2, \ldots, i_n)$ be a sequence in $I$ such that $s_{i_1} s_{i_2} \ldots s_{i_n}$ is a reduced expression of $w_0$. For $i \in I$ let $T'_{i,-1} : \mathbf{U} \to \mathbf{U}$ be the algebra automorphism defined in [L93, §37]. Then the elements

$$E_{\mathbf{h}}^{\mathcal{C}} = E_{i_1}^{(c_1)} T'_{i_1,-1}(E_{i_2}^{(c_2)} T'_{i_1,-1} T'_{i_2,-1}(E_{i_3}^{(c_3)} \ldots T'_{i_1,-1} T'_{i_2,-1} \ldots T'_{i_{n-1},-1}(E_{i_n}^{(c_n)}$$

(where $\mathcal{C} = (c_1, c_2, \ldots, c_n)$ runs through $\mathbf{N}^n$) are contained in $\mathbf{U}^+$ and form a basis of $\mathbf{U}^+$. Under our isomorphism $\mathfrak{f} \to \mathbf{U}^+$, $x \mapsto x^+$ this gives rise to a basis $\beta$ of $\mathfrak{f}$ (depending on $\mathbf{h}$) of the form $\sqcup_{\nu \in \mathbf{N}[I]} \beta_\nu$ where $\beta_\nu = \beta \cap \mathfrak{f}_\nu$. For $\mathcal{C} \in \mathbf{N}^n$, the element $e_{\mathbf{h}}^{\mathcal{C}}$ of $\beta$ defined by $(e_{\mathbf{h}}^{\mathcal{C}})^+ = E_{\mathbf{h}}^{\mathcal{C}}$ is contained in $\beta_\nu$ for a well defined $\nu \in \mathbf{N}[I]$, denoted by $[\mathcal{C}]$. By [L93, 38.2.3, 1.4.4], for $\mathcal{C}, \mathcal{C}'$ in $\mathbf{N}^n$ we have

$$(e_{\mathbf{h}}^{\mathcal{C}}, e_{\mathbf{h}}^{\mathcal{C}'}) = \delta_{\mathcal{C},\mathcal{C}'} \prod_{k \in [1,n], s \in [1,c_k]} (1 - v^{-2s})^{-1}$$

hence

$$(e_{\mathbf{h}}^{\mathcal{C}})^* = \prod_{k \in [1,n], s \in [1,c_k]} (1 - v^{-2s}) e_{\mathbf{h}}^{\mathcal{C}}$$

where $^*$ refers to $\beta$. We see that

$$\Theta = \sum_{\mathcal{C} \in \mathbf{N}[I]} f(\mathcal{C}) e_{\mathbf{h}}^{\mathcal{C}} \otimes e_{\mathbf{h}}^{\mathcal{C}}$$

where

$$f(\mathcal{C}) = (-v)^{\mathrm{tr}[\mathcal{C}]} \prod_{k \in [1,n], s \in [1,c_k]} (1 - v^{-2s}).$$

By [L93, 41.1.3], for $\mathcal{C} \in \mathbf{N}^n$ we have $e_{\mathbf{h}}^{\mathcal{C}} \in {}_{\mathcal{A}}\mathfrak{f}$. We also have $f(\mathcal{C}) \in \mathcal{A}$. We see that 0.3(a) holds.

## 2. The canonical topological basis

**2.1.** Let $\mathbf{B}$ be the canonical basis of $\mathfrak{f}$, see [L93, 14.4]. We have $\mathbf{B} = \sqcup_{\nu \in \mathbf{N}[I]} \mathbf{B}_\nu$ where $\mathbf{B}_\nu = \mathbf{B} \cap \mathfrak{f}_\nu$. For $b \in \mathbf{B}_\nu$ we write $|b| = \nu$. As in [L93, 24.3.1], we define a partial order $\leq$ on $\mathbf{B} \times \mathbf{B}$: we say that $(b, b') \leq (\tilde{b}, \tilde{b}')$ if

$\mathrm{tr}(|b|) - \mathrm{tr}(|b'|) = \mathrm{tr}(|\tilde{b}|) - \mathrm{tr}(|\tilde{b}'|)$

$\mathrm{tr}(|b|) - \mathrm{tr}(|\tilde{b}|) = \mathrm{tr}(|b'|) - \mathrm{tr}(|\tilde{b}'|)$

and either

$\mathrm{tr}(|b|) < \mathrm{tr}(|\tilde{b}|)$ and $\mathrm{tr}(|b'|) < \mathrm{tr}(|\tilde{b}'|)$

or

$b = \tilde{b}$ and $b' = \tilde{b}'$.

Let $(d_1, d_1') \in \mathbf{B} \times \mathbf{B}$. There is a unique element $X = X_{d_1,d_1'} \in (\mathfrak{f} \otimes \mathfrak{f})\hat{}$ such that $\Theta \bar{X} = X$ and

$$X = \sum_{(d_2,d_2') \in \mathbf{B} \times \mathbf{B}} p_{d_1,d_1';d_2,d_2'} d_2 \otimes d_2'$$

where

$p_{d_1,d_1';d_1,d_1'} = 1$,

$p_{d_1,d_1';d_2,d_2'} \in v^{-1}\mathbf{Z}[v^{-1}]$ if $(d_1, d_1') \neq (d_2, d_2')$,

$p_{d_1,d_1';d_2,d_2'} = 0$ unless $(d_1, d_1') \leq (d_2, d_2')$.

See [L93, 30.1.3].

The set $\hat{\mathbf{B}} = \{X_{d_1,d_1'}; d_1 \in \mathbf{B}, d_1' \in \mathbf{B}\}$ is the canonical topological basis of $(\mathfrak{f} \otimes \mathfrak{f})\hat{}$. (It is not a basis in the usual sense.)

**2.2.** We have

(a) $\Theta = \sum_{(b,b')\in\mathbf{B}\times\mathbf{B}} a_{b,b'} b \otimes b'$ where $a_{b,b'} \in \mathcal{A}$ is zero unless $|b| = |b'|$.

This follows from 0.3(a) since $\mathbf{B}_\nu$ is known to be an $\mathcal{A}$-basis of ${}_{\mathcal{A}}\mathfrak{f}_\nu$ for any $\nu$.

**2.3.** The equation $\Theta\bar{X} = X$ in 2.1 can now be written as follows:

(a)

$$\sum_{(b,b')\in\mathbf{B}\times\mathbf{B},(d_2,d_2')\in\mathbf{B}\times\mathbf{B}} a_{b,b'}\bar{p}_{d_1,d_1';d_2,d_2'} bd_2 \otimes b'd_2' = \sum_{(d_2,d_2')\in\mathbf{B}\times\mathbf{B}} p_{d_1,d_1';d_2,d_2'} d_2 \otimes d_2'.$$

**2.4.** If $I = \{i\}$, we have

$$X_{1,1} = \sum_{s\geq 0} v^{-s^2}\theta_i^{(s)} \otimes \theta_i^{(s)}.$$

If $I = \{i, j\}$ and $i \cdot j = -1$ we have

$$\begin{aligned} X_{1,1} =& 1 \otimes 1 + v^{-1}\theta_i \otimes \theta_i + v^{-1}\theta_j \otimes \theta_j + v^{-4}\theta_i^{(2)} \otimes \theta_i^{(2)} + v^{-4}\theta_j^{(2)} \otimes \theta_j^{(2)} \\ &+ v^{-1}\theta_i\theta_j \otimes \theta_j\theta_i + v^{-1}\theta_j\theta_i \otimes \theta_i\theta_j + \dots. \end{aligned}$$

## 3. Comparison of $\hat{\mathbf{B}}$ with the canonical bases of tensor products

**3.1.** For $\lambda \in \mathbf{N}[I]$ we set $\Lambda_\lambda = \mathfrak{f}/\sum_{i\in I} \mathfrak{f}\theta_i^{\lambda(i)+1}$. This is an $\mathfrak{f}$-module in an obvious way. Let $\pi_\lambda : \mathfrak{f} \to \Lambda_\lambda$ be the obvious map. Let $\eta_\lambda = \pi_\lambda(1)$. Now $^{-}: \mathfrak{f} \to \mathfrak{f}$ induces an involution $\Lambda_\lambda \to \Lambda_\lambda$ denoted again by $^{-}$.

There is a unique $\mathbf{U}$-module structure $\underline{\Lambda}_\lambda$ on the vector space $\Lambda_\lambda$ in which for $x \in \mathfrak{f}$, the action of $x^-$ is the same as the action of $x$ on the $\mathfrak{f}$-module $\Lambda_\lambda$, and $E_i\eta_\lambda = 0$, $K_i\eta_\lambda = v^{\lambda(i)}\eta_\lambda$, $K_{-i}\eta_\lambda = v^{-\lambda(i)}\eta_\lambda$, for $i \in I$. See [L93, 3.5.6]. Let $\mathbf{B}(\lambda) = \{b \in \mathbf{B}; \pi_\lambda(b) \neq 0\}$. Then $b \mapsto \pi_\lambda(b)$ is a bijection from $\mathbf{B}(\lambda)$ to a basis $\mathbf{B}[\lambda]$ of $\Lambda_\lambda$. See [L93, 14.4.11]. The $\mathbf{U}$-module ${}^\omega\underline{\Lambda}_\lambda$ is defined as in 0.1.

We write $\xi_{-\lambda}$ instead of $\eta_\lambda$ when we are referring to ${}^\omega\underline{\Lambda}_\lambda$.

**3.2.** For $\lambda, \lambda'$ in $\mathbf{N}[I]$, we consider the $\mathbf{Q}(v)$-vector space ${}^\omega\underline{\Lambda}_\lambda \otimes \underline{\Lambda}_{\lambda'}$ and the group homomorphism $\Psi : {}^\omega\underline{\Lambda}_\lambda \otimes \underline{\Lambda}_{\lambda'} \to {}^\omega\underline{\Lambda}_\lambda \otimes \underline{\Lambda}_{\lambda'}$ given by

$$f b_2^+ \xi_{-\lambda} \otimes b_2'^{\,-} \eta\lambda_{\lambda'} \mapsto \bar{f} \sum_{b,b' \text{ in } \mathbf{B}} a_{b,b'} b^- b_2^+ \xi_{-\lambda} \otimes b'^+ b_2'^{\,-} \eta_{\lambda'}$$

for $b_2 \in \mathbf{B}(\lambda), b_2' \in \mathbf{B}(\lambda'), f \in \mathbf{Q}(v)$. (Here $a_{b,b'}$ is as in 2.2; all but finitely terms in the sum are zero so that the sum makes sense.)

Let $(b_1, b_1') \in \mathbf{B}(\lambda) \times \mathbf{B}(\lambda')$. There is a unique element

$$Z = Z_{b_1,b_1'} \in {}^\omega\underline{\Lambda}_\lambda \otimes \underline{\Lambda}_{\lambda'}$$

such that $\Psi(Z) = Z$ and

$$Z = \sum_{b_2\in\mathbf{B}(\lambda),b_2'\in\mathbf{B}(\lambda')} \rho_{b_1,b_1';b_2,b_2'} b_2^+ \xi_{-\lambda} \otimes b_2'^{\,-} \eta_{\lambda'}$$

where

$\rho_{b_1,b'_1;b_1,b'_1} = 1$,

$\rho_{b_1,b'_1;b_2,b'_2} \in v^{-1}\mathbf{Z}[v^{-1}]$ if $(b_1, b'_1) \neq (b_2, b'_2)$,

$\rho_{b_1,b'_1;b_2,b'_2} = 0$ unless $(b_1, b'_1) \geq (b_2, b'_2)$.

See [L93, 24.3.3].

Note that $\{Z_{b_1,b'_1}; (b_1, b'_1) \in \mathbf{B}(\lambda) \times \mathbf{B}(\lambda')\}$ is the canonical basis $\mathbf{B}[\lambda, \lambda']$ of the vector space ${}^{\omega}\underline{\Lambda}_{\lambda} \otimes \underline{\Lambda}_{\lambda'}$.

**3.3.** The equation $\Psi(\bar{Z}) = Z$ can be written as

$$
\begin{aligned}
& \sum_{b_2 \in \mathbf{B}(\lambda), b'_2 \in \mathbf{B}(\lambda')} \bar{\rho}_{b_1,b'_1;b_2,b'_2} \sum_{b,b' in \mathbf{B}} a_{b,b'} b^+ b_2^- \eta_\lambda \otimes b'^+ {b'_2}^- \eta_{\lambda'} \\
\text{(a)} \qquad & = \sum_{b_2 \in \mathbf{B}(\lambda), b'_2 \in \mathbf{B}(\lambda')} \rho_{b_1,b'_1;b_2,b'_2} b_2^- \eta_\lambda \otimes {b'_2}^- \eta_{\lambda'}
\end{aligned}
$$

(We have used that $b_2^+ \xi_{-\lambda} = b_2^- \eta_\lambda$, $b^- b_2^+ \xi_{-\lambda} = b^+ b_2^- \eta_\lambda$.)

Let $op : I \to I$ be the opposition involution. For $\lambda \in \mathbf{N}[I]$ we set $op\lambda = \sum_{i \in I} \lambda(op(i)) i \in \mathbf{N}[I]$.

Let $\tilde{\eta}_\lambda$ (resp. $\tilde{\eta}_{\lambda'}$ be the unique vector in $\mathbf{B}[\lambda]$ (resp. $\mathbf{B}[\lambda']$) such that $F_i \tilde{\eta}_\lambda = 0$ (resp. $F_i \tilde{\eta}_{\lambda'} = 0$) for all $i \in I$.

There is a unique bijection $\mathbf{B}(\lambda) \xrightarrow{\sim} \mathbf{B}(op\lambda)$ (denoted by $b \mapsto b!$) such that $b^- \eta_\lambda = b!^+ \tilde{\eta}_\lambda$ for any $b \in \mathbf{B}(\lambda)$. See [L93, §21].

Similarly, there is a unique bijection $\mathbf{B}(\lambda') \xrightarrow{\sim} \mathbf{B}(op\lambda')$ (denoted by $b \mapsto b!!$) such that $b^- \eta_{\lambda'} = b!!^+ \tilde{\eta}_{\lambda'}$ for any $b \in \mathbf{B}(\lambda')$. We can rewrite (a) as follows.

$$
\begin{aligned}
& \sum_{b_2 \in \mathbf{B}(\lambda), b'_2 \in \mathbf{B}(\lambda')} \bar{\rho}_{b_1,b'_1;b_2,b'_2} \sum_{b,b' in \mathbf{B}} a_{b,b'} b^+ b_2!^+ \tilde{\eta}_\lambda \otimes b'^+ b'_2!!^+ \tilde{\eta}_{\lambda'} \\
\text{(b)} \qquad & = \sum_{b_2 \in \mathbf{B}(\lambda), b'_2 \in \mathbf{B}(\lambda')} \rho_{b_1,b'_1;b_2,b'_2} b_2!^+ \tilde{\eta}_\lambda \otimes b'_2!!^+ \tilde{\eta}_{\lambda'}
\end{aligned}
$$

We have an isomorphism of vector spaces $\Lambda_{op\lambda} \to \underline{\Lambda}_\lambda$ given by $c \mapsto c^+ \tilde{\eta}_\lambda$ for $c \in \mathbf{B}(op\lambda)$ (and an analogous isomorphism for $\lambda'$ instead of $\lambda$); using this we rewrite (b) as follows.

$$
\begin{aligned}
& \sum_{b_2 \in \mathbf{B}(\lambda), b'_2 \in \mathbf{B}(\lambda')} \bar{\rho}_{b_1,b'_1;b_2,b'_2} \sum_{b,b' \text{ in } \mathbf{B}} a_{b,b'} \pi_{op\lambda}(b b_2!) \otimes \pi_{op\lambda'}(b' b'_2!!) \\
\text{(c)} \qquad & = \sum_{b_2 \in \mathbf{B}(\lambda), b'_2 \in \mathbf{B}(\lambda')} \rho_{b_1,b'_1;b_2,b'_2} \pi_{op\lambda}(b_2!) \otimes \pi_{op\lambda'}(b'_2!!)
\end{aligned}
$$

(equality in $\Lambda_{op\lambda} \otimes \Lambda_{op\lambda'}$).

We now use new variables $d_1 = b_1!, d_2 = b_2!, d'_1 = b'_1!!, d'_2 = b'_2!!$ and we write $\tilde{\rho}_{d_1,d'_1;d_2,d'_2} = \rho_{b_1,b'_1;b_2,b'_2}$.

We see that for any $d_1 \in \mathbf{B}(op\lambda), d'_1 \in \mathbf{B}(op\lambda')$ we have

$$\sum_{d_2 \in \mathbf{B}(op\lambda), d'_2 \in \mathbf{B}(op\lambda')} \overline{\tilde{\rho}}_{d_1,d'_1;d_2,d'_2} \sum_{b,b' \text{ in } \mathbf{B}} a_{b,b'} \pi_{op\lambda}(bd_2) \otimes \pi_{op\lambda'}(b'd'_2)$$

$$\text{(d)} \qquad = \sum_{d_2 \in \mathbf{B}(op\lambda), d'_2 \in \mathbf{B}(op\lambda')} \tilde{\rho}_{d_1,d'_1;d_2,d'_2} \pi_{op\lambda}(d_2) \otimes \pi_{op\lambda'}(d'_2)$$

(equality in $\Lambda_{op\lambda} \otimes \Lambda_{op\lambda'}$).

The conditions on $\rho$ in 3.2 become the following conditions on $\tilde{\rho}$:

$\tilde{\rho}_{d_1,d'_1;d_1,d'_1} = 1$,

$\tilde{\rho}_{d_1,d'_1;d_2,d'_2} \in v^{-1}\mathbf{Z}[v^{-1}]$ if $(d_1, d'_1) \neq (d_2, d'_2)$,

$\tilde{\rho}_{d_1,d'_1;d_2,d'_2} = 0$ unless $(d_1, d'_1) \leq (d_2, d'_2)$.

(We use that $\text{tr}(|b_1|) - \text{tr}(|b_2|) = -\text{tr}(|b_1!|) + \text{tr}(|b_2!|)$ and $\text{tr}(|b'_1|) - \text{tr}(|b'_2|) = -\text{tr}(|b'_1!!|) + \text{tr}(|b'_2!!|)$.)

There is a well defined linear map $\Pi : (\mathfrak{f} \otimes \mathfrak{f})\hat{\ } \to \Lambda_{op\lambda} \otimes \Lambda_{op\lambda'}$ such that for any $\nu, \nu'$ the restriction of $\Pi$ to $\mathfrak{f}_\nu \otimes \mathfrak{f}_{\nu'}$ is the restriction of $\pi_{op\lambda} \oplus \pi_{op\lambda} : \mathfrak{f} \otimes \mathfrak{f} \to \Lambda_{op\lambda} \otimes \Lambda_{op\lambda'}$.

Applying $\Pi$ to 2.3 with $d_1 \in \mathbf{B}(op\lambda), d'_1 \in \mathbf{B}(op\lambda')$ we obtain an identity like (d) but with $p_{d_1,d'_1;d_2,d'_2}$ instead of $\tilde{\rho}_{d_1,d'_1;d_2,d'_2}$. (We use that if $d_2 \in \mathbf{B} - \mathbf{B}(op\lambda), b \in \mathbf{B}$ then $\pi_{op\lambda}d_2 = 0, \pi_{op\lambda}(bd_2) = 0$; if $d'_2 \in \mathbf{B} - \mathbf{B}(op\lambda'), b' \in \mathbf{B}$ then $\pi_{op\lambda'}d'_2 = 0, \pi_{op\lambda'}(b'd'_2) = 0$.) By the uniqueness of $\tilde{\rho}_{d_1,d'_1;d_2,d'_2}$ we see that the following holds.

**Theorem 3.4.** *(a) Assume that $d_1 \in \mathbf{B}(op\lambda), d'_1 \in \mathbf{B}(op\lambda')$, $d_2 \in \mathbf{B}(op\lambda), d'_2 \in \mathbf{B}(op\lambda')$. We have*

$$p_{d_1,d'_1;d_2,d'_2} = \tilde{\rho}_{d_1,d'_1;d_2,d'_2}.$$

*(b) Equivalently, if $b_1 \in \mathbf{B}(\lambda), b'_1 \in \mathbf{B}(\lambda')$, $b_2 \in \mathbf{B}(\lambda), b'_2 \in \mathbf{B}(\lambda')$, then*

$$p_{b_1!,b'_1!!;b_2!,b'_2!!} = \rho_{b_1,b'_1;b_2,b'_2}.$$

**3.5.** In [FH26] it is proved that in the setup of 3.4(b) we have $\rho_{b_1,b'_1;b_2,b'_2} \in \mathbf{N}[v^{-1}]$. Using 3.4(b) we see that $p_{b_1!,b'_1!!;b_2!,b'_2!!} \in \mathbf{N}[v^{-1}]$. It follows that for $c_1, c_2, c'_1, c'_2$ in $\mathbf{B}$ we have

(a) $p_{c_1,c'_1;c_2,c'_2} \in \mathbf{N}[v^{-1}]$.

Indeed we can find $\lambda, \lambda'$ in $\mathbf{N}[I]$ such that $c_1 \in \mathbf{B}(op\lambda), c_2 \in \mathbf{B}(op\lambda)$, $c'_1 \in \mathbf{B}(op\lambda'), c'_2 \in \mathbf{B}(op\lambda')$.

Department of Mathematics, M.I.T., Cambridge, MA 02139